\documentclass[11pt,a4paper]{article}
\usepackage[T1]{fontenc}
\usepackage[utf8]{inputenc}
\usepackage[margin=1.12in]{geometry}
\usepackage{amsmath,amssymb,amsthm,mathtools}
\usepackage{newtxtext,newtxmath,microtype}
\usepackage{cite}
\usepackage{tabularx,booktabs,array}
\usepackage[hidelinks,hyperfootnotes=false]{hyperref}
\hypersetup{pdftitle={Boundedness of a New Class of Maximal Singular Integrals and Its Applications},pdfauthor={Xin Cheng and Baode Li}}
\numberwithin{equation}{section}
\newtheorem{theorem}{Theorem}[section]
\newtheorem{lemma}[theorem]{Lemma}

\newtheorem{corollary}[theorem]{Corollary}

\theoremstyle{definition}
\newtheorem{definition}{Definition}[section]
\theoremstyle{remark}

\newcommand{\R}{\mathbb R}
\newcommand{\C}{\mathbb C}
\newcommand{\Sph}{\mathbb S^{d-1}}
\newcommand{\ind}{\mathbf 1}
\newcommand{\HL}{\mathcal M}
\newcommand{\dd}{\,\mathrm d}
\newcommand{\Tmax}{T^{\psi}_{\Omega,*}}
\newcommand{\Teps}{T^{\psi}_{\Omega,\varepsilon}}
\newcommand{\Keps}{K^{\psi}_{\varepsilon}}
\newcommand{\HH}{\mathcal H(\Omega,\psi)}
\DeclareMathOperator{\supp}{supp}
\DeclareMathOperator{\dist}{dist}
\allowdisplaybreaks[2]
\title{$H^1$-$L^1$ Boundedness of a New Class of Maximal Singular Integrals and Its Applications}
\author{Xin Cheng and Baode Li\textsuperscript{*}}
\date{}
\renewenvironment{abstract}{%
  \small
  \begin{quote}
  \noindent\textbf{\abstractname}\enspace\ignorespaces
}{%
  \end{quote}
}
\begin{document}
\maketitle
\makeatletter
\begingroup
\renewcommand{\thefootnote}{}
\long\def\@makefntext#1{\noindent#1}
\footnotetext{\par
\textit{Funding.} Xin Cheng is supported by the Scientific Research Program Funded by Shaanxi Provincial Education Department (No.~24JK0284).\quad
Baode Li is supported by the National Natural Science Foundation of China (Nos.\,12661020,\,12561018) and Natural Science Foundation of Xinjiang Uygur Autonomous Region (Nos.\,2024D01C40,\,2026D01C40). 
\par
\textsuperscript{*}Corresponding author}
\endgroup
\makeatother
\begin{abstract}
We study the boundedness of maximal singular integral operators associated with radial cutoffs. Let angular kernel $\Omega$ be a measurable function on $\Sph$ and satisfies the spherical cancellation condition. First, when $\Omega\in L^\infty(\Sph;\C)$, we establish the $L^p$ boundedness, $1<p<\infty$, and a weak-type $(1,1)$ estimate for maximal singular integrals associated with standard radial cutoffs. Furthermore, when $\Omega$ is nonzero and satisfies the Dini condition, we show that, for every nondecreasing standard radial cutoff $\psi$, the maximal singular integral operator $T^{\psi}_{\Omega,*}$ is bounded from $H^1$ to $L^1$ if and only if $\psi$ satisfies the Dini condition; this is also equivalent to the existence of a $(1,\infty)$-atom $a_\Omega$ such that $T^{\psi}_{\Omega,*}a_\Omega\in L^1(\R^d)$. In addition, if $\Omega$ is continuous and nonzero and $\psi$ is a standard radial cutoff with a jump discontinuity, then $T^{\psi}_{\Omega,*}:H^1\to L^{1,q}$ is bounded for $1\le q \le \infty$ if and only if $q=\infty$. Finally, we apply these results to the Poisson equation: when $f\in H^1$, radial truncation approximations of the second weak derivatives of the solution to $-\Delta u=f$ are uniformly controlled in $L^1$ over all truncation scales, and the approximations converge stably.
\end{abstract}

\section{Introduction and main results}\label{sec:intro}
The theory of singular integrals and their maximal truncating operators is an important tool in harmonic analysis for studying the boundedness of operators and the convergence of integrals \cite{calderonzygmund,davidjourne,christ,seeger,hytonenlacey,hytonenperez,dipliniolihytonenli,tanhanli}. Let $d\ge2$ and let $\Omega\in L^1(\Sph)$ satisfy the cancellation condition
\begin{equation}\label{eq:mean}
 \int_{\Sph}\Omega(\theta)\dd\sigma(\theta)=0,
\end{equation}
where $\sigma$ denotes surface measure on the unit sphere. Set
\[
 K(z)=\frac{\Omega(z/|z|)}{|z|^d},\qquad z\in\R^d\setminus\{0\}.
\]
The associated singular integral operator and its maximal hard truncation are defined, respectively, by
\[
 T_\Omega f(x)=\operatorname{p.v.}\int_{\R^d}K(x-y)f(y)\dd y
\]
and
\[
 T_{\Omega,*}f(x)=\sup_{\varepsilon>0}
 \left|\int_{|x-y|>\varepsilon}K(x-y)f(y)\dd y\right|.
\]
Unlike estimates for principal-value operators, maximal-truncation estimates must control the integral simultaneously at every truncation scale. In particular, in the strong endpoint problem from $H^1$ to $L^1$, such control is useful both for studying principal-value convergence and for obtaining an integrable majorant for truncated approximations. For example, the second weak derivatives of a solution of the Poisson equation $-\Delta u=f$ can be represented by singular integrals of $f$; see \cite{stein}. When $f$ is perturbed and the truncation scale $\varepsilon>0$ is allowed to vary arbitrarily, an endpoint estimate for the entire truncation family is therefore natural. This motivates our study of strong endpoint estimates for radial truncations.

Previous work on maximal truncations and the associated families of truncated operators has addressed $L^p$ boundedness, BMO commutator estimates, weighted weak endpoint estimates, strong endpoint estimates on Hardy spaces, and variation and jump inequalities. Table~\ref{tab:previous-endpoint} lists representative results directly concerning maximal truncations or their associated truncation families; results for the singular integral operators themselves are not included.

\begin{table}[htbp]
\centering
\caption{Previous bounds for maximal singular integral truncations and related operators}
\label{tab:previous-endpoint}
\scriptsize
\setlength{\tabcolsep}{3pt}
\renewcommand{\arraystretch}{1.2}
\begin{tabularx}{\textwidth}{@{}>{\raggedright\arraybackslash}p{1.85cm}>{\raggedright\arraybackslash}p{2.30cm}>{\raggedright\arraybackslash}X >{\raggedright\arraybackslash}p{1.15cm}>{\raggedright\arraybackslash}p{3.45cm}@{}}
\toprule
Reference & Operator & Kernel assumptions & Cutoff & Main bounds / endpoint results\\
\midrule
Calder\'on--Zygmund \cite{calderonzygmund}
& $T_{\Omega,*}$
& $\Omega$ odd in $L^1$, or even in $L\log L$, with the corresponding cancellation condition
& Hard
& $L^p\to L^p$, $1<p<\infty$\\
\addlinespace
Chen--Ding \cite{chending}
& BMO commutator $[b,T_\Omega^*]$
& $b\in BMO$, $\Omega\in F_\alpha(\Sph)$ for some $\alpha>2$, with spherical mean zero
& Hard (dyadic)
& $[b,T_\Omega^*]:L^p\to L^p$, $\frac{\alpha}{\alpha-1}<p<\alpha$; all $1<p<\infty$ if $\Omega\in\bigcap_{\alpha>2}F_\alpha(\Sph)$\\
\addlinespace
Hyt\"onen--P\'erez \cite{hytonenperez}
& C--Z maximal truncation $T^*$
& Standard C--Z kernel and the corresponding $L^2$ boundedness
& Hard
& $L^1(M_{(\log L)^\epsilon}\omega)\to L^{1,\infty}(\omega)$, $0<\epsilon\le1$\\
\addlinespace
Liu \cite{liu}
& Variation, oscillation and jump operators for truncated Hilbert transforms
& One-dimensional Hilbert kernel
& Rough or smooth
& Failure of $H^1\to L^1$ boundedness for rough variation and oscillation; strong endpoint bounds for smooth variation, oscillation and $\lambda$-jump operators\\
\addlinespace
Honz\'ik \cite{honzik}
& Rough maximal truncation $T_{\Omega,*}$
& $\Omega\in L^\infty(\Sph)$, with spherical mean zero
& Hard
& Local $L(\log\log L)^{2+\epsilon}\to L^{1,\infty}$, $\epsilon>0$\\
\addlinespace
Bhojak--Mohanty \cite{bhojakmohanty}
& Rough maximal truncation $T_{\Omega,*}$
& $\Omega\in L\log L(\Sph)$, with spherical mean zero
& Hard
& $L\log\log L\to L^{1,\infty}$\\
\addlinespace
Tao--Hu \cite{taohu}
& Rough maximal truncation $T_{\Omega,*}$
& $\Omega\in L^\infty(\Sph)$, with spherical mean zero
& Hard
& $L\log\log L(\omega)\to L^{1,\infty}(\omega)$\\
\addlinespace
Lai \cite{lai}
& Rough maximal truncation $T_{\Omega,*}$
& $\Omega\in L\log L(\Sph)$, with spherical mean zero
& Hard
& Weak-type $(1,1)$: $L^1\to L^{1,\infty}$\\
\addlinespace
Bhojak--Shrivastava \cite{bhojakshrivastava}
& $q$-variation and jump operators for the truncation family
& $\Omega\in L\log L(\Sph)$, with spherical mean zero
& Hard family
& Weak-type $(1,1)$ for jump and $q$-variation operators ($q>2$), implying weak-type $(1,1)$ for the maximal truncation\\
\bottomrule
\end{tabularx}
\end{table}

Here $F_\alpha(\Sph)$ is the Grafakos--Stefanov class consisting of those $\Omega\in L^1(\Sph)$ for which
\[
 \sup_{\xi\in\Sph}\int_{\Sph}|\Omega(\theta)|\left(\log^+\frac{1}{|\xi\cdot\theta|}\right)^{1+\alpha}\dd\sigma(\theta)<\infty.
\]
Chen and Ding also establish $L^p$ bounds for the commutators $[b,T_\Omega]$, $[b,M_\Omega]$, and $[b,g_\Omega]$; the table records their maximal-commutator result, which is most directly related to maximal truncations. The results in Table~\ref{tab:previous-endpoint} concern hard truncations, BMO commutators of maximal hard truncations, particular smooth truncations, and variation and jump estimates for truncation families. For general radial cutoffs, however, a precise characterization of how radial regularity determines the $H^1$-to-$L^1$ boundedness of the maximal operator is still lacking.

By contrast, in the far-field estimate for a Hardy space atom under a usual singular integral, one typically uses cancellation to introduce the kernel difference $K(x-y)-K(x-c)$, thereby improving the critical decay $|x|^{-d}$. For maximal truncations, however, the truncation scale may depend on the observation point. Even far from the support of an atom, its positive and negative parts may be affected differently by the truncation, preventing full use of cancellation. Consequently, maximal hard truncations can fail to be bounded from $H^1$ to $L^1$ even when the angular kernel has good regularity. Thus, in addition to angular regularity, the radial cutoff profile itself plays an important role in strong endpoint behavior.

To investigate the effect of radial truncation on the strong endpoint boundedness of maximal singular integrals, we replace the classical hard cutoff by a general radial cutoff. A bounded Borel function $\psi:[0,\infty)\to\C$ is called an \emph{admissible radial cutoff} if $\psi=0$ on $[0,\rho]$ for some $\rho>0$. It is called a \emph{standard radial cutoff} if
\begin{equation}\label{eq:standard}
 \psi(t)=0\quad(0\le t\le1),\qquad
 \psi(t)=1\quad(t\ge2).
\end{equation}
For an admissible cutoff and $\varepsilon>0$, define
\begin{equation}\label{eq:operators}
 \begin{gathered}
 K_\varepsilon^\psi(z)=K(z)\psi(|z|/\varepsilon),\qquad
 T_{\Omega,\varepsilon}^\psi f(x)=\int_{\R^d}K_\varepsilon^\psi(x-y)f(y)\dd y,\\
 T_{\Omega,*}^\psi f(x)=\sup_{\varepsilon>0}|T_{\Omega,\varepsilon}^\psi f(x)|,
 \end{gathered}
\end{equation}
with the convention $K_\varepsilon^\psi(0)=0$. In particular, the hard cutoff
\[
 \psi_H(t)=\ind_{(1,\infty)}(t)
\]
is standard, and its associated maximal operator $T_{\Omega,*}^{\psi_H}$ is precisely $T_{\Omega,*}$.

To formulate the angular and radial regularity conditions, for $\Omega\in C(\Sph;\C)$ and a standard radial cutoff $\psi$, define
\begin{align*}
 \omega_\Omega(t)&=\sup_{\substack{\theta,\eta\in\Sph\\|\theta-\eta|\le t}}|\Omega(\theta)-\Omega(\eta)|,\\
 \omega_\psi(t)&=\sup_{\substack{u,v\ge0\\|u-v|\le t}}|\psi(u)-\psi(v)|,
\end{align*}
and set
\begin{equation}\label{eq:dini}
 D_\Omega=\int_0^1\omega_\Omega(t)\frac{\dd t}{t},\qquad
 D_\psi=\int_0^1\omega_\psi(t)\frac{\dd t}{t}.
\end{equation}
We say that the angular kernel $\Omega$ satisfies the angular Dini condition if $D_\Omega<\infty$, and that the radial cutoff $\psi$ satisfies the radial Dini condition if $D_\psi<\infty$. Throughout the paper, we write
\[
 M=\|\Omega\|_{L^\infty(\Sph)},\qquad P=\|\psi\|_{L^\infty([0,\infty))}.
\]

Before turning to the strong endpoint problem, we first establish the $L^p$ bounds and the weak-type $(1,1)$ estimate for general standard radial cutoffs. The result requires only boundedness of the angular kernel and the spherical cancellation condition; neither angular nor radial Dini regularity, continuity, or monotonicity of the cutoff is needed.

\begin{theorem}[$L^p$ boundedness and weak-type $(1,1)$]\label{thm:lp}
Let $\Omega\in L^\infty(\Sph;\C)$ satisfy \eqref{eq:mean}, and let $\psi$ be a bounded Borel standard radial cutoff. Then
\begin{equation}\label{eq:lp-bound}
 \begin{aligned}
 \|T^\psi_{\Omega,*}f\|_p
 &\le C_{d,p}M(1+P)\|f\|_p,
 &&f\in L^p(\R^d),\quad 1<p<\infty,\\
 \|T^\psi_{\Omega,*}f\|_{L^{1,\infty}}
 &\le C_dM(1+P)\|f\|_1,
 &&f\in L^1(\R^d).
 \end{aligned}
\end{equation}
Here $L^{1,\infty}$ denotes weak $L^1$. If, in addition, $\Omega$ is continuous and nonzero, then for every standard cutoff taking values in $[0,1]$,
\begin{equation}\label{eq:lp-uniform}
 \|T^\psi_{\Omega,*}\|_{L^p(\R^d)\to L^p(\R^d)}
 \asymp_{d,p,\Omega}1,\qquad 1<p<\infty.
\end{equation}
\end{theorem}

Theorem~\ref{thm:lp} shows that the $L^p$ and weak endpoint estimates for general standard radial cutoffs follow solely from the size and cancellation assumptions above. We now turn to the radial regularity relevant to strong endpoint boundedness.

The radial Dini condition arises naturally from the far-field estimate for a Hardy space atom supported in the unit ball. At distance $R$, the error due to variation of the radial cutoff is controlled by
\[
 R^{-d}\omega_\psi(C/R).
\]
By polar integration and a change of variables, its far-field integrability is therefore closely related to
\[
 \int_{R_0}^{\infty}\omega_\psi(C/R)\frac{\dd R}{R}
 =\int_0^{C/R_0}\omega_\psi(t)\frac{\dd t}{t}.
\]
Thus the radial Dini integral measures the accumulation of radial cancellation errors across truncation scales.

The necessity of the radial Dini condition is more subtle, since pointwise increments of the cutoff may be diminished when averaged against an atom with cancellation. We use a test atom supported on two disjoint balls of equal volume, aligned along a direction in which the angular kernel $\Omega$ is nonzero. When the cutoff is nondecreasing, this geometric construction yields a controlled separation of the cutoff values on the two balls, providing the key lower bound for the necessity argument.

\begin{theorem}[Radial Dini characterization]\label{thm:characterization}
Let $\Omega\in C(\Sph;\C)$ be nonzero and satisfy \eqref{eq:mean} and $D_\Omega<\infty$. There exists a $(1,\infty)$-atom $a_\Omega$, independent of the radial cutoff, such that for every nondecreasing standard radial cutoff $\psi:[0,\infty)\to\R$, the following conditions are equivalent:
\begin{enumerate}
 \item[(i)] $D_\psi<\infty$;
 \item[(ii)] $\Tmax:H^1(\R^d)\to L^1(\R^d)$ is bounded;
 \item[(iii)] $\Tmax a_\Omega\in L^1(\R^d)$.
\end{enumerate}
More precisely, there are constants $c,C>0$, depending only on $d$ and $\Omega$, such that
\begin{equation}\label{eq:quant-atom}
 \|\Tmax a_\Omega\|_1\ge cD_\psi-C(1+D_\Omega).
\end{equation}
Moreover,
\begin{equation}\label{eq:norm-equivalence}
 \|\Tmax\|_{H^1\to L^1}\asymp_{d,\Omega} 1+D_\psi.
\end{equation}
\end{theorem}

For nondecreasing standard cutoffs, \eqref{eq:lp-bound}, \eqref{eq:lp-uniform}, and \eqref{eq:norm-equivalence} show that the usual $L^p$ operator norms and weak-$L^1$ quasi-norms are uniformly controlled, whereas the strong endpoint norm is equivalent to $1+D_\psi$. This highlights the role of the radial Dini condition in the strong endpoint estimate. In fact, the sufficiency and norm upper bound in Theorem~\ref{thm:characterization} do not depend on monotonicity; they follow from the uniform integral H\"ormander estimate below.

\begin{theorem}[Uniform Dini estimate]\label{thm:strong}
Let $\Omega\in C(\Sph;\C)$ and let $\psi$ be a standard radial cutoff. If $D_\Omega+D_\psi<\infty$, then
\begin{equation}\label{eq:hormander}
 \HH:=\sup_{h\ne0}\int_{|z|>4|h|}\sup_{\varepsilon>0}
 |\Keps(z-h)-\Keps(z)|\dd z
 \le C_d(PD_\Omega+MP+MD_\psi).
\end{equation}
If, in addition, \eqref{eq:mean} holds, then
\begin{equation}\label{eq:strong}
 \|\Tmax f\|_1\le C_d\big[M(1+P)+PD_\Omega+MD_\psi\big]\|f\|_{H^1},
 \qquad f\in H^1(\R^d).
\end{equation}
\end{theorem}

In contrast to the Dini case, we next consider radial cutoffs with jump discontinuities. For a nonzero continuous angular kernel, a nonzero jump in the cutoff not only destroys $H^1\to L^1$ boundedness; even after enlarging the target to the Lorentz space $L^{1,q}$, $1\le q<\infty$, the corresponding estimate still fails.

\begin{theorem}[Jump obstruction and Lorentz optimality]\label{thm:jump}
Let $\Omega\in C(\Sph;\C)$ be nonzero and let $\psi$ be an admissible radial cutoff. Suppose that for some $t_0>0$ the one-sided limits of $\psi$ exist and satisfy
\[
 J:=\psi(t_0+)-\psi(t_0-)\ne0.
\]
Then $\Tmax$: $H^1\rightarrow L^{1,q}$ is not bounded for $1\le q<\infty$. If \eqref{eq:mean} holds for $\Omega$ and $\psi$ is a standard radial cutoff, then $\Tmax:H^1\to L^{1,q}$ is bounded for $1\le q\le\infty$ if and only if $q=\infty$.
\end{theorem}

Taking $t_0=1$ and $J=1$ in the preceding theorem gives the following consequence for the hard truncation.
\begin{corollary}
For every nonzero continuous angular kernel $\Omega$, Then $T_{\Omega,*}$: $H^1\rightarrow L^{1,q}$ is not bounded for $1\le q<\infty$. If \eqref{eq:mean} holds for $\Omega$, then $T_{\Omega,*}:H^1\to L^{1,q}$ is bounded for $1\le q\le\infty$ if and only if $q=\infty$..
\end{corollary}

Theorem~\ref{thm:characterization} characterizes strong endpoint boundedness for nondecreasing cutoffs, while Theorem~\ref{thm:jump} describes the obstruction caused by a nonzero jump. A natural question is whether the radial Dini condition remains necessary when the cutoff is continuous but no longer monotone. We construct the following continuous nonmonotone standard cutoff and obtain the corresponding endpoint estimate.

\begin{theorem}[Nonmonotone cutoffs]\label{thm:nonmonotone}
There exists a continuous nonmonotone standard cutoff $\psi_1:[0,\infty)\to[0,1]$, independent of $\Omega$, such that $D_{\psi_1}=\infty$ and
\begin{equation}\label{eq:nonmonotone}
 \|T^{\psi_1}_{\Omega,*}f\|_1\le C_d(M+D_\Omega)\|f\|_{H^1}
\end{equation}
for every $\Omega\in C(\Sph;\C)$ satisfying \eqref{eq:mean} and $D_\Omega<\infty$. Moreover, for every nonzero $\Omega\in C(\Sph;\C)$, the uniform integral H\"ormander quantity defined in \eqref{eq:hormander} satisfies
\[
 \mathcal H(\Omega,\psi_1)=\infty.
\]
\end{theorem}

Theorem~\ref{thm:nonmonotone} shows that, for general continuous nonmonotone cutoffs, neither the radial Dini condition nor the uniform integral H\"ormander condition is necessarily required for strong endpoint boundedness.

As an application of the preceding theory, we finally consider the Poisson equation on the whole space. Even when the source term belongs to $H^1$ and the second weak derivatives of the solution belong to $L^1$, the maximal operator associated with the classical hard truncation need not be integrable in $L^1$. The suitable radial cutoffs studied here overcome this strong-endpoint obstruction and provide uniform $L^1$ control over all truncation scales for radially truncated approximations of the second weak derivatives. We further give a Dini characterization of this control for nondecreasing standard radial cutoffs and prove that the approximations still converge stably in $L^1$ when the source term is perturbed in $H^1$ and the truncation scale tends to zero. This illustrates the role and advantage of radial cutoff regularity in approximating the second weak derivatives of solutions to the Poisson equation.

The remainder of the paper is organized as follows. Section~\ref{sec:prelim} gives the required preliminaries. Section~\ref{sec:lp-proof} proves Theorem~\ref{thm:lp}. Section~\ref{sec:geometry} studies the obstruction caused by jump discontinuities. Sections~\ref{sec:dini} and \ref{sec:necessity} establish, respectively, the sufficiency of the radial Dini condition and its necessity for nondecreasing cutoffs. Section~\ref{sec:nonmonotone} constructs a continuous nonmonotone cutoff and proves the corresponding $H^1\to L^1$ endpoint estimate. Section~\ref{sec:pde} discusses the application to the Poisson equation.

\section{Preliminaries}\label{sec:prelim}
Throughout, $A\lesssim B$ means $A\le CB$, where the constant is independent of the scale variables; dependence on other parameters will be indicated where relevant. We write $A\asymp B$ for two inequalities of this kind. All logarithms are natural. The ball of radius $r$ centered at $c$ is denoted by $B(c,r)$, and $v_d=|B(0,1)|$. In this section we assume that $\Omega\in L^\infty(\Sph)$.

\subsection{Measurability}
Let $\psi$ be an admissible cutoff with $\psi=0$ on $[0,\rho]$. For $1\le p<\infty$ and its conjugate exponent $p'$, direct integration gives
\[
 \|K_\varepsilon^\psi\|_{p'}
 \le C_{d,p}MP(\rho\varepsilon)^{-d/p},
 \qquad \varepsilon>0,
\]
where $p'=\infty$ when $p=1$. Thus the convolution in \eqref{eq:operators} is absolutely convergent for every $x$ whenever $f\in L^p$, and
\[
 \sup_x|T_{\Omega,\varepsilon}^\psi f(x+b)
              -T_{\Omega,\varepsilon}^\psi f(x)|
 \le\|K_\varepsilon^\psi\|_{p'}
      \|f(\cdot+b)-f\|_p\longrightarrow0
 \quad(b\to0).
\]
Hence the convolution at each fixed scale is continuous. The supremum of the continuous family $|T_{\Omega,\varepsilon}^\psi f|$ is lower semicontinuous, so $T_{\Omega,*}^\psi f$ is measurable. The maximal operator is sublinear and, whenever both sides are finite, satisfies
\[
 |T_{\Omega,*}^\psi f-T_{\Omega,*}^\psi g|
 \le T_{\Omega,*}^\psi(f-g).
\]
If both $\Omega$ and $\psi$ are continuous, then for each fixed scale the kernel difference in \eqref{eq:hormander} is continuous in $(z,h)$, and its supremum over scales is measurable. We will use this fact when applying Tonelli's theorem.

\subsection{Atoms}
\begin{definition}[Atoms]
A $(1,2)$-atom is a function $a$ supported in a ball $B$ and satisfying $\|a\|_2\le|B|^{-1/2}$ and $\int a=0$. A $(1,\infty)$-atom satisfies the same support and cancellation conditions and $\|a\|_\infty\le|B|^{-1}$.
\end{definition}
Every $(1,\infty)$-atom is also a $(1,2)$-atom, and all these atoms satisfy $\|a\|_1\le1$. The classical atomic decomposition \cite{coifman,feffermanstein,grafakos} states that every $f\in H^1(\R^d)$ can be written as
$f=\sum_j\lambda_ja_j$, where each $a_j$ is a $(1,2)$-atom, the series converges in both $H^1$ and $L^1$, and
\begin{equation}\label{eq:atomic}
 \sum_j|\lambda_j|\le C_d\|f\|_{H^1}.
\end{equation}
For finite atomic decompositions and related boundedness criteria, see \cite{meda}.

\begin{lemma}[Atomic criterion]\label{lem:atomic-criterion}
Let $\psi$ be an admissible cutoff. If every $(1,2)$-atom $a$ satisfies
$\|T_{\Omega,*}^\psi a\|_1\le A$, then
\[
 \|T_{\Omega,*}^\psi f\|_1\le C_dA\|f\|_{H^1},
 \qquad f\in H^1(\R^d).
\]
\end{lemma}
\begin{proof}
Take the decomposition in \eqref{eq:atomic} and set $f_N=\sum_{j=1}^N\lambda_ja_j$. For each fixed $\varepsilon>0$,
\[
 \|T_{\Omega,\varepsilon}^\psi(f_N-f)\|_\infty
 \le\|K_\varepsilon^\psi\|_\infty\|f_N-f\|_1\longrightarrow0.
\]
It follows that $T_{\Omega,*}^\psi f\le\liminf_N T_{\Omega,*}^\psi f_N$. By Fatou's lemma and sublinearity,
\[
 \|T_{\Omega,*}^\psi f\|_1
 \le\liminf_N\sum_{j=1}^N|\lambda_j|\|T_{\Omega,*}^\psi a_j\|_1
 \le C_dA\|f\|_{H^1}.
\]
\end{proof}

\subsection{Lorentz spaces}
\begin{definition}[Lorentz spaces]
For a measurable function $F$, let $\mu_F(\lambda)=|\{x:|F(x)|>\lambda\}|$. We use the equivalent quasi-norms
\begin{equation}\label{eq:lorentz}
 \begin{aligned}
 \|F\|_{L^{1,q}}^q
 &=\int_0^\infty[\lambda\mu_F(\lambda)]^q\frac{\dd\lambda}{\lambda},
 &&1\le q<\infty,\\
 \|F\|_{L^{1,\infty}}
 &=\sup_{\lambda>0}\lambda\mu_F(\lambda).
 \end{aligned}
\end{equation}
The space $L^{1,q}(\R^d)$ consists of measurable functions with finite corresponding quasi-norm.
\end{definition}
In particular, $L^{1,1}=L^1$ by the layer-cake formula.

\section[Proof of Theorem 1.1: Lp and weak-type bounds]{Proof of Theorem~\ref{thm:lp}: $L^p$ and weak-type bounds}\label{sec:lp-proof}
\begin{proof}
Let $T_{\Omega,\varepsilon}$ denote the hard-truncation operator. Since the difference between a general standard cutoff and the hard cutoff is supported in the annulus $\varepsilon<|x-y|<2\varepsilon$, we have
\[
 |T^\psi_{\Omega,\varepsilon}f(x)-T_{\Omega,\varepsilon}f(x)|
 \le M(1+P)\varepsilon^{-d}
       \int_{|x-y|<2\varepsilon}|f(y)|\dd y
 \le C_dM(1+P)\HL f(x),
\]
where $\HL$ is the Hardy--Littlewood maximal operator. Consequently,
\begin{equation}\label{eq:comparison}
 T^\psi_{\Omega,*}f
 \le T_{\Omega,*}f+C_dM(1+P)\HL f.
\end{equation}
The classical homogeneous maximal-truncation theorem \cite{calderonzygmund} gives
\[
 \|T_{\Omega,*}f\|_p\le C_{d,p}M\|f\|_p,\qquad 1<p<\infty.
\]
Combining this estimate with the strong $(p,p)$ boundedness of $\HL$ proves the first inequality in \eqref{eq:lp-bound}. On the other hand, Lai \cite[Theorem~1.1]{lai} proved a weak-type estimate for the rough maximal hard truncation. Applying that result to the normalized angular kernel $\Omega/M$ when $M>0$ gives $\|T_{\Omega,*}f\|_{L^{1,\infty}}\le C_dM\|f\|_1$. For complex-valued kernels and functions, apply the estimate separately to real and imaginary parts; the case $M=0$ is immediate. Combining this estimate, \eqref{eq:comparison}, and the weak-type $(1,1)$ bound for $\HL$, for any $f\in L^1(\R^d)$ and $\lambda>0$ we obtain
\[
\begin{aligned}
 |\{x:T^\psi_{\Omega,*}f(x)>\lambda\}|
 &\le |\{x:T_{\Omega,*}f(x)>\lambda/2\}|\\
 &\quad+|\{x:C_dM(1+P)\HL f(x)>\lambda/2\}|\\
 &\le \frac{C_dM(1+P)}{\lambda}\|f\|_1.
\end{aligned}
\]
Multiplying by $\lambda$ and taking the supremum over $\lambda>0$ proves the second inequality in \eqref{eq:lp-bound}.

It remains to prove the lower bound in \eqref{eq:lp-uniform}. The upper bound follows from \eqref{eq:lp-bound}, since $0\le\psi\le1$. Choose $\theta_0\in\Sph$ such that $K(\theta_0)\ne0$. By continuity of $K$ away from the origin, there is $0<r<1/4$ such that
\[
 |K(x-y)-K(\theta_0)|\le \tfrac12|K(\theta_0)|
\]
whenever $x\in W:=B(\theta_0,r)$ and $y\in B(0,r)$. Fix a nonnegative function $g\in C_c^\infty(B(0,r))$ with $\int g=1$. Choose
\[
 0<\varepsilon_0<\frac{1-2r}{2}.
\]
For the above $x$ and $y$, we have $|x-y|>1-2r>2\varepsilon_0$, so every standard cutoff satisfies
$\psi(|x-y|/\varepsilon_0)=1$. It follows that
\[
 \begin{aligned}
 T^\psi_{\Omega,*}g(x)
 &\ge \left|\int_{\R^d}K(x-y)g(y)\dd y\right|\\
 &\ge |K(\theta_0)|-\int_{\R^d}|K(x-y)-K(\theta_0)|g(y)\dd y\\
 &\ge \tfrac12|K(\theta_0)|,\qquad x\in W.
 \end{aligned}
\]
Consequently,
\[
 \|T^\psi_{\Omega,*}\|_{L^p(\R^d)\to L^p(\R^d)}
 \ge \frac{|W|^{1/p}|K(\theta_0)|}{2\|g\|_p}>0.
\]
This lower bound is independent of $\psi$, and completes the proof.
\end{proof}

\section{Proof of Theorem~\ref{thm:jump}: weak endpoint and Lorentz optimality}\label{sec:geometry}
Fix $\theta_0\in\Sph$ and put
\begin{equation}\label{eq:balls}
 B_0=B(0,1),\qquad E_-=B(-\theta_0/2,1/8),\qquad E_+=B(\theta_0/2,1/8),\qquad
 a=\frac{\ind_{E_-}-\ind_{E_+}}{|B_0|}.
\end{equation}
The balls are disjoint and contained in $B_0$, with $|E_-|=|E_+|=8^{-d}|B_0|$. In particular, $\int a=0$, $\|a\|_\infty=|B_0|^{-1}$, and $a$ is a $(1,\infty)$-atom.
\begin{lemma}[Separation at observation-dependent scales]\label{lem:geometry}
Let $R\ge2$, $\theta\in\Sph$ with $\theta\cdot\theta_0\ge3/4$, and $\tau>0$. Then
\begin{align}
 \tau|\theta-y/R|&\ge\tau\left(1+\frac1{16R}\right),&&y\in E_-,\label{eq:geom-minus}\\
 \tau|\theta-y/R|&\le\tau\left(1-\frac1{16R}\right),&&y\in E_+,\label{eq:geom-plus}\\
 \big||\theta-y/R|-1\big|&\le\frac5{8R},&&y\in E_-\cup E_+.\label{eq:geom-abs}
\end{align}
\end{lemma}
\begin{proof}
For $y\in E_-$, one has $\theta\cdot y\le-1/4$ and $|y|\le5/8$. Thus
\[
 |R\theta-y|-R=\frac{-2R\theta\cdot y+|y|^2}{|R\theta-y|+R}
 \ge\frac{R/2}{2R+5/8}\ge\frac1{16}.
\]
For $y\in E_+$, one has $\theta\cdot y\ge1/4$ and $|y|\le5/8$, so
\[
 R-|R\theta-y|=\frac{2R\theta\cdot y-|y|^2}{R+|R\theta-y|}
 \ge\frac{R/2-25/64}{2R+5/8}\ge\frac1{16},
\]
where the last inequality holds for $R\ge2$. Dividing by $R$ and multiplying by $\tau$ gives \eqref{eq:geom-minus}--\eqref{eq:geom-plus}. The reverse triangle inequality gives \eqref{eq:geom-abs}.
\end{proof}

We record an angular approximation estimate to be used both in the jump case and in the necessity argument for monotone cutoffs. For $R\ge2$, set
\begin{equation}\label{eq:Q}
 Q_R(\theta,y)=R^d K(R\theta-y)=\frac{\Omega((\theta-y/R)/|\theta-y/R|)}{|\theta-y/R|^d}.
\end{equation}
For $|y|\le5/8$ one has $|\theta-y/R|\in[11/16,21/16]$ and
\[
 \left|\frac{\theta-y/R}{|\theta-y/R|}-\theta\right|
 \le \frac{2|y|/R}{1-|y|/R}\le\frac2R.
\]
Writing $v=\theta-y/R$ and using the triangle inequality, the mean value theorem, and \eqref{eq:geom-abs}, we obtain
\begin{align*}
 |Q_R(\theta,y)-\Omega(\theta)|
 &=\left|\,|v|^{-d}\Omega\!\left(\frac{v}{|v|}\right)
 -|v|^{-d}\Omega(\theta)+|v|^{-d}\Omega(\theta)-\Omega(\theta)\,\right|\\
 &\le |v|^{-d}|\Omega(v/|v|)-\Omega(\theta)|+M\big||v|^{-d}-1\big|\\
 &\le C_d\big[\omega_\Omega(2/R)+M\big||v|-1\big|\big]\\
 &\le C_d[\omega_\Omega(2/R)+M/R].
\end{align*}
Thus
\begin{equation}\label{eq:Q-error}
 \sup_{\substack{\theta\in\Sph\\|y|\le5/8}}|Q_R(\theta,y)-\Omega(\theta)|
 \le C_d\left[\omega_\Omega(2/R)+M/R\right]=:e_\Omega(R).
\end{equation}
In particular, $e_\Omega(R)\to0$ as $R\to\infty$.

\begin{proof}[Proof of Theorem~\ref{thm:jump}]
Choose $\theta_0$ with $\Omega(\theta_0)\ne0$. By continuity, there are $\gamma\in(3/4,1)$ and $m>0$ such that
\begin{equation}\label{eq:cap}
 U=\{\theta\in\Sph:\theta\cdot\theta_0>\gamma\},\qquad |\Omega(\theta)|\ge m\quad(\theta\in U).
\end{equation}
Use the atom in \eqref{eq:balls} with this orientation. For $x=R\theta$, choose the scale $\varepsilon=R/t_0$ and write
\begin{equation}\label{eq:IR}
 I_R(\theta)=R^d T^\psi_{\Omega,R/t_0}a(R\theta)
 =\int Q_R(\theta,y)\psi(t_0|\theta-y/R|)a(y)\dd y.
\end{equation}
By Lemma~\ref{lem:geometry}, the cutoff arguments on $E_-$ lie in $(t_0,t_0+5t_0/(8R)]$, and on $E_+$ they lie in $[t_0-5t_0/(8R),t_0)$. Define
\begin{align*}
 \eta_-(R)&=\sup_{0<u\le5t_0/(8R)}|\psi(t_0+u)-\psi(t_0+)|,\\
 \eta_+(R)&=\sup_{0<u\le5t_0/(8R)}|\psi(t_0-u)-\psi(t_0-)|.
\end{align*}
Both quantities tend to zero by the assumed one-sided limits. Combining \eqref{eq:IR}, \eqref{eq:Q-error} and the equal volumes of $E_-$ and $E_+$ yields
\begin{align*}
 \sup_{\theta\in U}|I_R(\theta)-8^{-d}\Omega(\theta)J|
 &\le P e_\Omega(R)\|a\|_1+8^{-d}M[\eta_-(R)+\eta_+(R)]\\
 &\longrightarrow0.
\end{align*}
Choose $R_0\ge2$ so that the error is at most $8^{-d}m|J|/2$ for $R\ge R_0$. Then
\[
 R^d\Tmax a(R\theta)\ge |I_R(\theta)|\ge 8^{-d}m|J|/2,
\]
which proves
\begin{equation}\label{eq:jump-lower}
 \Tmax a(R\theta)\ge cR^{-d},\qquad \theta\in U,\ R\ge R_0.
\end{equation}
Since $|x-y|\ge |x|/2$ on $\supp a$ for $|x|\ge2$, the size estimate
\[
 |\Teps a(x)|\le 2^d MP|x|^{-d}\|a\|_1
\]
is uniform in $\varepsilon$ and gives
\begin{equation}\label{eq:jump-upper}
 \Tmax a(x)\le C|x|^{-d},\qquad |x|\ge2.
\end{equation}

Let $F=\Tmax a$ and enlarge $R_0$ if necessary. Polar integration yields, for $L\ge2R_0$,
\begin{equation*}
 \int_{R_0<|x|<L}F(x)\dd x\asymp\log(L/R_0).
\end{equation*}
Indeed, by \eqref{eq:jump-lower}, with $c_0>0$ denoting the constant in that estimate,
\[
 \int_{R_0<|x|<L}F(x)\dd x
 \ge c_0\sigma(U)\int_{R_0}^L\frac{\dd R}{R}
 =c_0\sigma(U)\log\frac{L}{R_0}.
\]
The upper bound follows from \eqref{eq:jump-upper}, with $C_0>0$ denoting its constant:
\[
 \int_{R_0<|x|<L}F(x)\dd x
 \le C_0\sigma(\Sph)\int_{R_0}^L\frac{\dd R}{R}
 =C_0\sigma(\Sph)\log\frac{L}{R_0}.
\]
To estimate the distribution function, set
\[
 \lambda_0:=\min\left\{1,\frac{c_0}{(2R_0)^d}\right\}.
\]
If $0<\lambda<\lambda_0$, then for $\theta\in U$ and
\[
 R_0<r<\left(\frac{c_0}{\lambda}\right)^{1/d},
\]
by \eqref{eq:jump-lower} we have $F(r\theta)\ge c_0r^{-d}>\lambda$. Consequently,
\begin{align*}
 \mu_F(\lambda)=|\{x:F(x)>\lambda\}|
 &\ge \left|\left\{r\theta:R_0<r<\left(\frac{c_0}{\lambda}\right)^{1/d},\ \theta\in U\right\}\right|\\
 &=\sigma(U)\int_{R_0}^{(c_0/\lambda)^{1/d}}r^{d-1}\dd r\\
 &=\frac{\sigma(U)}{d}\left(\frac{c_0}{\lambda}-R_0^d\right)\\
 &\ge\frac{\sigma(U)c_0}{d}(1-2^{-d})\lambda^{-1}=:\frac{c}{\lambda}.
\end{align*}
On the other hand, by \eqref{eq:jump-upper},
\[
 \{x:|x|\ge2,\ F(x)>\lambda\}\subset\{x:\lambda<F(x)\le C_0|x|^{-d}\}.
\]
Since $\lambda<1$,
\[
 \mu_F(\lambda)\le |B_0|2^d+|B_0|C_0\lambda^{-1}
 \le |B_0|(2^d+C_0)\lambda^{-1}=: \frac{C}{\lambda}.
\]
It follows that $\lambda\mu_F(\lambda)\asymp1$ as $\lambda\downarrow0$. Hence
\[
 \int_0^{\lambda_0}[\lambda\mu_F(\lambda)]^q\frac{\dd\lambda}{\lambda}=\infty,
 \qquad 1\le q<\infty.
\]
By \eqref{eq:lorentz}, $F\notin L^{1,q}$ for every $1\le q<\infty$. This implies that $\Tmax:H^1\to L^{1,q}$ is not bounded for $1\le q<\infty$. If the spherical mean is zero and $\psi$ is standard, Theorem~\ref{thm:lp} and the embedding $H^1\hookrightarrow L^1$ give the boundedness of $\Tmax:H^1\to L^{1,\infty}$.
\end{proof}

\section[Proof of Theorem 1.3: the strong endpoint]{Proof of Theorem~\ref{thm:strong}: the strong $H^1\rightarrow L^1$ endpoint}\label{sec:dini}
\begin{lemma}[Uniform kernel differences]\label{lem:diff}
Let $\Omega\in C(\Sph;\C)$ and let $\psi$ be a continuous standard cutoff. For $z\ne0$ and $|h|\le |z|/4$, put $\delta=|h|/|z|$. Then
\begin{equation}\label{eq:diff}
 \sup_{\varepsilon>0}|\Keps(z-h)-\Keps(z)|
 \le\frac{C_d}{|z|^d}\left[P\omega_\Omega(8\delta/3)+MP\delta+M\omega_\psi(8\delta/3)\right].
\end{equation}
\end{lemma}
\begin{proof}
Write $A(u)=\Omega(u/|u|)$, $H(u)=|u|^{-d}$ and $p_\varepsilon(u)=\psi(|u|/\varepsilon)$. We decompose the kernel difference into three terms:
\begin{align*}
	\Keps(z-h)-\Keps(z)
	&=[A(z-h)-A(z)]H(z-h)p_\varepsilon(z-h)\\
	&\quad+A(z)[H(z-h)-H(z)]p_\varepsilon(z-h)\\
	&\quad+A(z)H(z)[p_\varepsilon(z-h)-p_\varepsilon(z)]\\
	&:=I_1+I_2+I_3.
\end{align*}
Since $3|z|/4\le |z-h|\le5|z|/4$,
\[
 \left|\frac{z-h}{|z-h|}-\frac z{|z|}\right|\le\frac{2|h|}{|z-h|}\le\frac83\delta.
\]
It follows, from the angular modulus of continuity and the mean value theorem, respectively, that
\begin{align*}
 |I_1|&\le P(3|z|/4)^{-d}\omega_\Omega(8\delta/3)
 \le C_dP|z|^{-d}\omega_\Omega(8\delta/3),\\
 |I_2|&\le MPd(3|z|/4)^{-d-1}|h|
 \le C_dMP|z|^{-d}\delta.
\end{align*}

For the third term, put $u=|z-h|/\varepsilon$ and $v=|z|/\varepsilon$. If $\psi(u)=\psi(v)$ there is nothing to prove. Otherwise, at least one of $u,v$ belongs to $[1,2]$: if both arguments were outside $[1,2]$, different values of the cutoff would require one below $1$ and the other above $2$, which is impossible since $u/v\in[3/4,5/4]$. Consequently,
\[
 \frac38|z|\le\varepsilon\le\frac54|z|,\qquad
 |u-v|\le\frac{|h|}{\varepsilon}\le\frac83\delta.
\]
Hence, uniformly in $\varepsilon$,
\begin{align*}
 |I_3|&\le M|z|^{-d}\omega_\psi(|u-v|)
 \le M|z|^{-d}\omega_\psi(8\delta/3),\\
 \sup_{\varepsilon>0}|\Keps(z-h)-\Keps(z)|
 &\le\sup_{\varepsilon>0}(|I_1|+|I_2|+|I_3|)\\
 &\le C_d|z|^{-d}\left[P\omega_\Omega(8\delta/3)
 +MP\delta+M\omega_\psi(8\delta/3)\right].
\end{align*}
This proves \eqref{eq:diff}.
\end{proof}
\begin{proof}[Proof of Theorem~\ref{thm:strong}]
The finiteness of $D_\psi$ implies $\omega_\psi(t)\to0$ as $t\downarrow0$: otherwise its nondecreasing property would imply divergence of the integral in \eqref{eq:dini}. Thus $\psi$ is continuous, and Lemma~\ref{lem:diff} applies. For $h\ne0$ and either modulus $\omega$ in \eqref{eq:dini}, the change of variables $t=8|h|/(3r)$ gives
\[
 \int_{4|h|}^\infty\omega(8|h|/(3r))\frac{\dd r}{r}
 =\int_0^{2/3}\omega(t)\frac{\dd t}{t}.
\]
Applying \eqref{eq:diff} and polar coordinates, we obtain
\begin{align*}
 &\int_{|z|>4|h|}\sup_{\varepsilon>0}|\Keps(z-h)-\Keps(z)|\dd z\\
 &\quad\le C_d\int_{4|h|}^{\infty}
 \left[P\omega_\Omega\left(\frac{8|h|}{3r}\right)
 +MP\frac{|h|}{r}+M\omega_\psi\left(\frac{8|h|}{3r}\right)\right]\frac{\dd r}{r}\\
 &\quad\le C_d\left[PD_\Omega+MP/4+MD_\psi\right].
\end{align*}
Taking the supremum over $h\ne0$ gives \eqref{eq:hormander}.

Assume now \eqref{eq:mean}. Let $a$ be a $(1,2)$-atom supported in $B=B(c,r)$. The near-field estimate follows from the $p=2$ case of Theorem~\ref{thm:lp} and Cauchy--Schwarz:
\begin{align*}
 \int_{4B}\Tmax a(x)\dd x
 &\le |4B|^{1/2}\|\Tmax a\|_2\\
 &\le C_dM(1+P)|4B|^{1/2}|B|^{-1/2}
 \le C_dM(1+P).
\end{align*}
For $x\notin4B$, cancellation gives
\[
 \Teps a(x)=\int_B[\Keps(x-y)-\Keps(x-c)]a(y)\dd y.
\]
Take absolute values and the supremum in $\varepsilon$. Tonelli's theorem, with $z=x-c$ and $h=y-c$, then yields
\begin{align*}
 \int_{(4B)^c}\Tmax a(x)\dd x
 &\le\int_B |a(y)|\int_{|z|>4r}\sup_{\varepsilon>0}
 |\Keps(z-h)-\Keps(z)|\dd z\dd y\\
 &\le\HH\|a\|_1\le\HH.
\end{align*}
The inner integral is zero when $h=0$; otherwise the integration region is contained in $\{|z|>4|h|\}$, up to a null boundary. Hence there is a uniform estimate
\begin{equation}\label{eq:atom-upper}
 \|\Tmax a\|_1\le C_dM(1+P)+\HH=:A.
\end{equation}
By Lemma~\ref{lem:atomic-criterion} and \eqref{eq:hormander},
\begin{align*}
 \|\Tmax f\|_1
 &\le C_d\big[M(1+P)+\HH\big]\|f\|_{H^1}\\
 &\le C_d\big[M(1+P)+PD_\Omega+MD_\psi\big]\|f\|_{H^1}.
\end{align*}
\end{proof}

\section[Proof of Theorem~\ref{thm:characterization}: characterization of boundedness and norm estimates]{Proof of Theorem~\ref{thm:characterization}: characterization of $H^{1}\rightarrow L^{1}$ boundedness and norm estimates}\label{sec:necessity}
\begin{lemma}[Modulus lower estimate]\label{lem:modulus-lower}
Let $\Omega\in C(\Sph;\C)$ be nonzero. There exist an atom $a$ of the form \eqref{eq:balls}, a nonempty open cap $U$ and constants $c,C>0$, depending only on $d,\Omega$, such that for every nondecreasing standard cutoff $\psi$, every $R\ge2$ and every $\theta\in U$,
\begin{equation}\label{eq:modulus-lower}
 R^d\Tmax a(R\theta)\ge
 c\,\omega_\psi(1/(8R))-C\left[\omega_\Omega(2/R)+M/R\right].
\end{equation}
\end{lemma}
\begin{proof}
Choose $\theta_0$, $U$ and $m$ as in \eqref{eq:cap}, and let $a$ be the corresponding atom. Monotonicity and \eqref{eq:standard} imply $0\le\psi\le1$. Fix $R\ge2$ and set $s=1/(8R)$. In the definition of $\omega_\psi(s)$ it suffices to take pairs $u,v\in[1,2]$ with $0\le v-u\le s$: ordering the pair and projecting each point onto $[1,2]$ does not change its cutoff value and does not increase its separation. Choose such a pair $u_R,v_R$ satisfying
\begin{equation}\label{eq:almost-max}
 \psi(v_R)-\psi(u_R)\ge\tfrac12\omega_\psi(s).
\end{equation}
If the modulus is zero any equal pair suffices; otherwise the defining supremum guarantees such a pair.

Set $\tau_R=(u_R+v_R)/2\in[1,2]$ and $\varepsilon_R=R/\tau_R$. Since $(v_R-u_R)/2\le1/(16R)\le\tau_R/(16R)$, Lemma~\ref{lem:geometry} gives
\begin{align*}
 \tau_R|\theta-y/R|&\ge\tau_R+\tau_R/(16R)\ge v_R,&&y\in E_-,\\
 \tau_R|\theta-y/R|&\le\tau_R-\tau_R/(16R)\le u_R,&&y\in E_+.
\end{align*}
For each fixed $R\ge2$, define the real-valued function $A_R$ on the spherical cap $U$ by
\[
 A_R(\theta)=\int_{\R^d}\psi(\tau_R|\theta-y/R|)a(y)\dd y.
\]
By monotonicity, $|E_-|=|E_+|=8^{-d}|B_0|$ and \eqref{eq:almost-max},
\begin{align}
 A_R(\theta)
 &=\frac{1}{|B_0|}\left(\int_{E_-}\psi(\tau_R|\theta-y/R|)\dd y
 -\int_{E_+}\psi(\tau_R|\theta-y/R|)\dd y\right)\notag\\
 &\ge\frac{|E_-|\psi(v_R)-|E_+|\psi(u_R)}{|B_0|}\notag\\
 &=8^{-d}[\psi(v_R)-\psi(u_R)]\notag\\
 &\ge\tfrac12 8^{-d}\omega_\psi(s)\ge0.\label{eq:AR}
\end{align}
Using \eqref{eq:Q}, we add and subtract $\Omega(\theta)A_R(\theta)$ to obtain
\begin{align*}
 R^d T^\psi_{\Omega,\varepsilon_R}a(R\theta)
 &=\Omega(\theta)A_R(\theta)+\mathcal E_R(\theta),\\
 \mathcal E_R(\theta)&=\int[Q_R(\theta,y)-\Omega(\theta)]\psi(\tau_R|\theta-y/R|)a(y)\dd y.
\end{align*}
Because $0\le\psi\le1$ and $\|a\|_1\le1$, \eqref{eq:Q-error} gives $|\mathcal E_R(\theta)|\le e_\Omega(R)$. Taking absolute values and using $|\Omega(\theta)|\ge m$ together with \eqref{eq:AR} yields
\[
 R^d\Tmax a(R\theta)\ge |\Omega(\theta)|A_R(\theta)-e_\Omega(R)
 \ge\tfrac12 8^{-d}m\omega_\psi(s)-e_\Omega(R).
\]
This is \eqref{eq:modulus-lower}.
\end{proof}

\begin{proof}[Proof of Theorem~\ref{thm:characterization}]
Theorem~\ref{thm:strong} gives (i)$\Rightarrow$(ii), and (ii)$\Rightarrow$(iii) follows from $a_\Omega\in H^1$. For (iii)$\Rightarrow$(i), let $a=a_\Omega$ and $U$ be given by Lemma~\ref{lem:modulus-lower}. For $L>2$, integrate that estimate in polar coordinates over the truncated cone to obtain
\begin{align}
 \int_{\substack{2<|x|<L\\x/|x|\in U}}\Tmax a(x)\dd x
 &\ge c\sigma(U)\int_2^L\omega_\psi(1/(8R))\frac{\dd R}{R}\notag\\
 &\quad-C\sigma(U)\int_2^L\left[\omega_\Omega(2/R)+M/R\right]\frac{\dd R}{R}.\label{eq:integrated-lower}
\end{align}
The second integral is at most $D_\Omega+M/2$, independently of $L$, since
\[
 \int_2^\infty\omega_\Omega(2/R)\frac{\dd R}{R}=D_\Omega.
\]
Changing variables $t=1/(8R)$, and using $0\le\omega_\psi\le1$, we have
\begin{align*}
 \int_2^L\omega_\psi(1/(8R))\frac{\dd R}{R}
 &=\int_{1/(8L)}^{1/16}\omega_\psi(t)\frac{\dd t}{t},\\
 D_\psi&\le\int_0^{1/16}\omega_\psi(t)\frac{\dd t}{t}+\log16.
\end{align*}
Letting $L\to\infty$ in \eqref{eq:integrated-lower}, by monotone convergence on the left and the preceding estimates,
\begin{align*}
 \|\Tmax a\|_1
 &\ge c\sigma(U)\int_0^{1/16}\omega_\psi(t)\frac{\dd t}{t}
       -C\sigma(U)(D_\Omega+M/2)\\
 &\ge c' D_\psi-C'(1+D_\Omega).
\end{align*}
This proves \eqref{eq:quant-atom} and (iii)$\Rightarrow$(i).

It remains to prove \eqref{eq:norm-equivalence}. Since $P\le1$, \eqref{eq:strong} yields the upper estimate, and \eqref{eq:quant-atom} gives
\[
 N_\psi:=\|\Tmax\|_{H^1\to L^1}\ge c_1D_\psi-C_1,
\]
where $c_1>0$ and $C_1\ge0$ depend only on $d,\Omega$. We establish a positive lower bound for $N_\psi$ independent of $\psi$. Choose $\theta_0$ with $\Omega(\theta_0)\ne0$. By homogeneity,
\[
 K(\theta_0)-K(2\theta_0)=(1-2^{-d})\Omega(\theta_0)\ne0.
\]
By continuity of $K$ away from the origin, there exist disjoint balls $G_1=B(-\theta_0,\eta)$ and $G_2=B(-2\theta_0,\eta)$, with $0<\eta<1/4$, and a ball $W=B(0,\eta)$ such that
\[
 |K(x-y_1)-K(x-y_2)-[K(\theta_0)-K(2\theta_0)]|
 \le\tfrac12|K(\theta_0)-K(2\theta_0)|
\]
for $x\in W$ and $y_i\in G_i$. Let $a_0=(\ind_{G_1}-\ind_{G_2})/|B(0,3)|$, a $(1,\infty)$-atom. Since $\dist(W,G_1\cup G_2)>0$, a sufficiently small $\varepsilon>0$ makes $\psi(|x-y|/\varepsilon)=1$ throughout these sets for every standard cutoff. Averaging the preceding difference inequality over $G_1\times G_2$ gives
\[
 \Tmax a_0(x)\ge \frac{|G_1|}{2|B(0,3)|}
 |K(\theta_0)-K(2\theta_0)|,\qquad x\in W.
\]
In particular,
\[
 N_\psi\ge\frac{\|\Tmax a_0\|_1}{\|a_0\|_{H^1}}
 \ge\frac{|W||G_1||K(\theta_0)-K(2\theta_0)|}
 {2|B(0,3)|\|a_0\|_{H^1}}=:c_0>0.
\]
For finite $D_\psi$, we therefore obtain
\begin{align*}
 1+D_\psi&\le \frac{N_\psi}{c_0}+\frac{N_\psi+C_1}{c_1}\\
 &\le\left(\frac1{c_0}+\frac1{c_1}+\frac{C_1}{c_0c_1}\right)N_\psi.
\end{align*}
The reverse inequality follows from \eqref{eq:strong}. The case $D_\psi=\infty$ follows from the equivalence already proved.
\end{proof}
\begin{corollary}\label{cor:hormander-equivalence}
Under the angular hypotheses of Theorem~\ref{thm:characterization}, if $\psi$ is a continuous nondecreasing standard cutoff, then the following three conditions are equivalent:
\[
 D_\psi<\infty,\qquad \mathcal H(\Omega,\psi)<\infty,\qquad
 T^\psi_{\Omega,*}:H^1\to L^1\ \text{is bounded}.
\]
\end{corollary}
\begin{proof}
Theorem~\ref{thm:strong} gives the first implication. By the atomic estimate \eqref{eq:atom-upper} and Lemma~\ref{lem:atomic-criterion}, finiteness of $\HH$ implies the stated boundedness. Finally, Theorem~\ref{thm:characterization} shows that this boundedness implies $D_\psi<\infty$.
\end{proof}
\section[Nonmonotone cutoffs and strong endpoint boundedness]{Proof of Theorem~\ref{thm:nonmonotone}: $H^1$-$L^1$ boundedness for nonmonotone cutoffs}\label{sec:nonmonotone}
Let $t_0\in(1,2)$, $0<\delta\le1/4$ and $h>0$. Assume $[t_0-\delta,t_0+\delta]\subset(1,2)$ and set
\[
 b(t)=h\left(1-\frac{|t-t_0|}{\delta}\right)_+.
\]
The maximal operator $T^b_{\Omega,*}$ is defined by \eqref{eq:operators} with $b$ in place of $\psi$.

\begin{lemma}[Uniform estimate for radial peaks]\label{lem:peak}
Let $\Omega\in C(\Sph;\C)$ with $D_\Omega<\infty$. Then
\begin{equation}\label{eq:peak-bound}
 \|T^b_{\Omega,*}f\|_1\le C_d h(M+D_\Omega)\|f\|_{H^1},\qquad f\in H^1(\R^d),
\end{equation}
where the constant is independent of $h,\delta,t_0$.
\end{lemma}
\begin{proof}
By the atomic criterion in Lemma~\ref{lem:atomic-criterion}, it suffices to show that every $(1,2)$-atom $a$ supported in a ball $B=B(c,r)$ satisfies
\[
 \|T^b_{\Omega,*}a\|_1\le C_dh(M+D_\Omega).
\]
Set $R=|x-c|$ and split the integral into two parts:
\begin{align*}
 \|T^b_{\Omega,*}a\|_1
 &=\int_{|x-c|\le4r}T^b_{\Omega,*}a(x)\dd x
   +\int_{|x-c|>4r}T^b_{\Omega,*}a(x)\dd x\\
 &=:J_1+J_2.
\end{align*}

To estimate $J_1$, note that $\supp b\subset[1,2]$ and $0\le b\le h$. Whenever $b(|x-y|/\varepsilon)\ne0$, we have $\varepsilon\le |x-y|\le2\varepsilon$. Thus, for every $\varepsilon>0$,
\begin{align*}
 |T^b_{\Omega,\varepsilon}a(x)|
 &\le\int_{\R^d}|K(x-y)|b\left(\frac{|x-y|}{\varepsilon}\right)|a(y)|\dd y\\
 &\le Mh\int_{\varepsilon\le|x-y|\le2\varepsilon}\frac{|a(y)|}{|x-y|^d}\dd y\\
 &\le Mh\varepsilon^{-d}\int_{|x-y|\le2\varepsilon}|a(y)|\dd y\\
 &\le C_dMh\,\HL a(x).
\end{align*}
Taking the supremum over $\varepsilon>0$ and using the Cauchy--Schwarz inequality together with the $L^2$ boundedness of $\HL$, we obtain
\begin{align*}
 J_1&\le C_dMh|4B|^{1/2}\|\HL a\|_2\le C_dMh|4B|^{1/2}\|a\|_2\\
 &\le C_dMh|4B|^{1/2}|B|^{-1/2}\le C_dMh.
\end{align*}

For $J_2$, we have $R>4r$. For each $\varepsilon>0$, set
\[
 E_{x,\varepsilon}=\{y\in B:(t_0-\delta)\varepsilon\le |x-y|\le(t_0+\delta)\varepsilon\}.
\]
By the support properties of $a$ and $b$,
\[
 T^b_{\Omega,\varepsilon}a(x)
 =\int_{E_{x,\varepsilon}}K(x-y)b\left(\frac{|x-y|}{\varepsilon}\right)a(y)\dd y.
\]
If $E_{x,\varepsilon}$ is empty, the truncated integral vanishes. Assume for the moment that it is nonempty. For $y\in E_{x,\varepsilon}$, the triangle and reverse triangle inequalities give
\[
 R-r\le|x-y|\le R+r.
\]
Since $R>4r$, we have $3R/4\le|x-y|\le5R/4$. Combining this with $\varepsilon\le|x-y|\le2\varepsilon$, we obtain
\[
 \frac{3R}{8}\le\varepsilon\le\frac{5R}{4}.
\]
Thus $\varepsilon\asymp R$ whenever the thin annulus meets the supporting ball. We next establish the measure estimate
\begin{equation}\label{eq:annular-volume}
 |E_{x,\varepsilon}|\le C_d r^{d-1}\min(r,\delta R).
\end{equation}
Write $x=c+Re$ with $|e|=1$, and express $y\in B$ as $y=c+se+w$, where $s\in\R$ and $w\in e^\perp$. For each fixed $w$ with $|w|\le r$, let
\[
 I_w=\{s\in\R:c+se+w\in E_{x,\varepsilon}\}.
\]
On the corresponding slice of $B$, set $F_w(s)=((R-s)^2+|w|^2)^{1/2}$. Then
\[
 F_w'(s)=-\frac{R-s}{((R-s)^2+|w|^2)^{1/2}},\qquad
 |F_w'(s)|\ge\frac{R-r}{R+r}\ge\frac35.
\]
Thus $F_w$ is strictly decreasing on this slice. By the mean value theorem, the radial thickness $2\delta\varepsilon$ of the annulus and the fact that the slice has length at most $2r$ give
\[
 |I_w|\le\min\left(2r,\frac{10}{3}\delta\varepsilon\right).
\]
By $\ind_{E_{x,\varepsilon}}(c+se+w)=\ind_{w}(s)$ and Fubini's theorem,
\begin{align*}
 |E_{x,\varepsilon}|
 &=\int_{e^\perp}\int_{\R}\ind_{E_{x,\varepsilon}}(c+se+w)\dd s\dd w\\
 &=\int_{|w|\le r}|I_w|\dd w\\
 &\le\int_{|w|\le r}\min\left(2r,\frac{10}{3}\delta\varepsilon\right)\dd w\\
 &\le C_dr^{d-1}\min(r,\delta\varepsilon)\le C_dr^{d-1}\min(r,\delta R).
\end{align*}
This proves \eqref{eq:annular-volume}, which also holds when $E_{x,\varepsilon}$ is empty.

If $\delta R<r$, that is, $4r<R<r/\delta$, then \eqref{eq:annular-volume} gives $|E_{x,\varepsilon}|\le C_dr^{d-1}\delta R$. Moreover, since $|x-y|\ge3R/4$ for $y\in B$, we have $|K(x-y)|\le C_dMR^{-d}$. Hence, by the Cauchy--Schwarz inequality and the size condition on the atom,
\begin{align*}
 |T^b_{\Omega,\varepsilon}a(x)|
 &\le C_dMhR^{-d}\int_{E_{x,\varepsilon}}|a(y)|\dd y\\
 &\le C_dMhR^{-d}\|a\|_2|E_{x,\varepsilon}|^{1/2}\\
 &\le C_dMhR^{-d}\left(\frac{\delta R}{r}\right)^{1/2}.
\end{align*}
Taking the supremum over $\varepsilon>0$ and integrating in polar coordinates, we obtain
\begin{align*}
 \int_{4r<|x-c|<r/\delta}T^b_{\Omega,*}a(x)\dd x
 &\le C_dMh\int_{4r}^{r/\delta}\left(\frac{\delta R}{r}\right)^{1/2}\frac{\dd R}{R}\\
 &\le C_dMh.
\end{align*}

Finally, consider the case $\delta R\ge r$ and $R>4r$, namely the far-field region $R\ge r/\delta$ (the spherical boundary has measure zero). Here the annular measure estimate no longer provides a small factor. To improve the critical decay $R^{-d}$, we use the cancellation of the atom $a$.

Put $z=x-c$ and $u=y-c$, so that $|u|\le r$, and write $K^b_\varepsilon(v)=K(v)b(|v|/\varepsilon)$. Since $\int_B a(y)\dd y=0$, we have
\begin{align*}
 T^b_{\Omega,\varepsilon}a(x)
 &=\int_B K^b_\varepsilon(z-u)a(y)\dd y
   -K^b_\varepsilon(z)\int_B a(y)\dd y\\
 &=\int_B\big[K^b_\varepsilon(z-u)-K^b_\varepsilon(z)\big]a(y)\dd y\\
 &=\int_B\big[K(z-u)-K(z)\big]b\left(\frac{|z-u|}{\varepsilon}\right)a(y)\dd y\\
 &\quad+\int_B K(z)\left[b\left(\frac{|z-u|}{\varepsilon}\right)-b\left(\frac{|z|}{\varepsilon}\right)\right]a(y)\dd y\\
 &=:E_1+E_2.
\end{align*}
For $E_1$, the angular estimate and the estimate for the radial size factor in the proof of Lemma~\ref{lem:diff} give
\[
 |K(z-u)-K(z)|\le C_dR^{-d}\left[\omega_\Omega\left(\frac{8r}{3R}\right)+\frac{Mr}{R}\right].
\]
Using $0\le b\le h$ and $\|a\|_1\le1$, we obtain
\[
 |E_1|\le C_dhR^{-d}\left[\omega_\Omega\left(\frac{8r}{3R}\right)+\frac{Mr}{R}\right].
\]
For $E_2$, note that $b$ is Lipschitz with constant $h/\delta$, so that
\[
 |b(s)-b(t)|\le\frac h\delta|s-t|,\qquad s,t\ge0.
\]
When $E_{x,\varepsilon}\ne\varnothing$, we have $\varepsilon\ge3R/8$. By the reverse triangle inequality, $|K(z)|\le MR^{-d}$, and $\|a\|_1\le1$, it follows that
\begin{align*}
 |E_2|&\le MR^{-d}\frac{h}{\delta\varepsilon}\int_B\big||z-u|-|z|\big|\,|a(y)|\dd y\\
 &\le C_dhR^{-d}\frac{Mr}{\delta R}.
\end{align*}
Consequently,
\[
 |T^b_{\Omega,\varepsilon}a(x)|\le C_dhR^{-d}\left[\omega_\Omega\left(\frac{8r}{3R}\right)+\frac{Mr}{R}+\frac{Mr}{\delta R}\right].
\]
If $E_{x,\varepsilon}$ is empty, the left-hand side vanishes and the same estimate holds. As the right-hand side is independent of $\varepsilon$, taking the supremum and integrating in polar coordinates yields
\begin{align*}
 \int_{|x-c|>r/\delta}T^b_{\Omega,*}a(x)\dd x
 &\le C_dh\int_{r/\delta}^{\infty}\left[\omega_\Omega\left(\frac{8r}{3R}\right)+\frac{Mr}{R}+\frac{Mr}{\delta R}\right]\frac{\dd R}{R}\\
 &\le C_dh\left[\int_0^{8\delta/3}\omega_\Omega(t)\frac{\dd t}{t}+M\delta+M\right]\\
 &\le C_dh(D_\Omega+M),
\end{align*}
Here we used the change of variables $t=8r/(3R)$ and the assumption $0<\delta\le1/4$, which implies $8\delta/3\le2/3<1$.

Combining the estimates on the two regions contributing to $J_2$, we obtain
\[
 J_2\le C_dh(D_\Omega+M).
\]
Combining the bounds for $J_1$ and $J_2$, we conclude that
\[
 \|T^b_{\Omega,*}a\|_1=J_1+J_2\le C_dh(M+D_\Omega).
\]
An application of Lemma~\ref{lem:atomic-criterion} now yields
\[
 \|T^b_{\Omega,*}f\|_1\le C_dh(M+D_\Omega)\|f\|_{H^1},\qquad f\in H^1(\R^d).
\]
\end{proof}

\begin{proof}[Proof of Theorem~\ref{thm:nonmonotone}]
Let $\phi(t)=\min\{1,2(t-3/2)_+\}$, a Lipschitz standard cutoff. For $j\ge1$ define
\[
 t_j=1+2^{-j-2},\qquad h_j=2^{-j},\qquad
 \delta_j=2^{-4j-8}\exp(-4^j),\qquad
 b_j(t)=h_j\left(1-\frac{|t-t_j|}{\delta_j}\right)_+.
\]
The intervals $[t_j-\delta_j,t_j+\delta_j]$ lie in $(1,3/2)$ and are pairwise disjoint: indeed, $\delta_j<2^{-j-5}$ and $t_j-t_{j+1}=2^{-j-3}>\delta_j+\delta_{j+1}$. Define
\begin{equation}\label{eq:peak-cutoff}
 \psi_1(t)=\phi(t)+\sum_{j=1}^{\infty}b_j(t).
\end{equation}
Since $\sum_j h_j=1$, the series converges uniformly. Disjointness of the supports and the vanishing of $\phi$ on $[0,3/2]$ imply that $\psi_1$ is continuous, standard, nonmonotone and takes values in $[0,1]$.

At the peak and its right endpoint, $\psi_1(t_j)=h_j$ and $\psi_1(t_j+\delta_j)=0$. Hence $\omega_{\psi_1}(\delta_j)\ge h_j$, and
\[
 D_{\psi_1}\ge h_j\int_{\delta_j}^1\frac{\dd t}{t}
 =h_j\log(1/\delta_j)\ge 2^j
\]
for every $j\ge1$. Thus $D_{\psi_1}=\infty$.

\emph{Divergence of the uniform integral H\"ormander quantity.}
Let $\Omega$ be any nonzero continuous angular kernel, and choose $e\in\Sph$ with $\Omega(e)\ne0$. There are an open cap $U$ containing $e$ and a constant $m>0$ such that $|\Omega(\theta)|\ge m$ and $\theta\cdot e>3/4$ for $\theta\in U$. In \eqref{eq:hormander} fix the translation $h=e$. For $z=R\theta$ with $\theta\in U$ and $R>4$, choose $\varepsilon_j=R/t_j$. Since $1<t_j<3/2$, the identity
\[
 R-|R\theta-e|=\frac{2R\theta\cdot e-1}{R+|R\theta-e|}
\]
and the triangle inequality give
\[
 \frac{1}{2R}\le t_j-\frac{|z-e|}{\varepsilon_j}\le\frac{2}{R}.
\]
For $2^{j+6}\le R\le(4\delta_j)^{-1}$, a nonempty interval by the choice of $\delta_j$, this displacement is at least $2\delta_j$ and at most $2^{-j-5}$. Since $t_j-t_{j+1}=2^{-j-3}$ and $\delta_{j+1}<2^{-j-6}$, we have
\[
 t_{j+1}+\delta_{j+1}<\frac{|z-e|}{\varepsilon_j}<t_j-\delta_j.
\]
Thus the shifted argument lies in the gap between two successive peaks, where $\psi_1=0$, while $\psi_1(|z|/\varepsilon_j)=\psi_1(t_j)=h_j$. Consequently,
\[
 |K^{\psi_1}_{\varepsilon_j}(z-e)-K^{\psi_1}_{\varepsilon_j}(z)|
 =h_jR^{-d}|\Omega(\theta)|\ge mh_jR^{-d}.
\]
Integrating this lower bound over $\theta\in U$ and the indicated range of $R$ yields, for each $j\ge1$,
\begin{align*}
 \mathcal H(\Omega,\psi_1)
 &\ge m\sigma(U)h_j\int_{2^{j+6}}^{1/(4\delta_j)}\frac{\dd R}{R}\\
 &=m\sigma(U)h_j\log\frac{1}{2^{j+8}\delta_j}\\
 &=m\sigma(U)2^{-j}(4^j+3j\log2).
\end{align*}
The last expression tends to infinity as $j\to\infty$. This proves the asserted divergence, without using the angular cancellation or Dini hypotheses.

\emph{Strong endpoint boundedness.}
Now assume \eqref{eq:mean} and $D_\Omega<\infty$. For $f\in H^1\subset L^1$ and every fixed $\varepsilon>0$, the truncated kernels associated with the partial sums in \eqref{eq:peak-cutoff} converge uniformly to the kernel associated with $\psi_1$: the cutoff difference vanishes for $|z|\le\varepsilon$, and on its complement $|K(z)|\le M\varepsilon^{-d}$. The convolutions therefore converge uniformly in $x$. The triangle inequality and the supremum in $\varepsilon$ give
\[
 T^{\psi_1}_{\Omega,*}f(x)\le T^\phi_{\Omega,*}f(x)+\sum_{j=1}^{\infty}T^{b_j}_{\Omega,*}f(x).
\]
Since $\phi$ is Lipschitz and standard, Theorem~\ref{thm:strong} yields $\|T^\phi_{\Omega,*}f\|_1\le C_d(M+D_\Omega)\|f\|_{H^1}$. Applying Lemma~\ref{lem:peak} and Tonelli's theorem to the sum, we obtain
\[
 \|T^{\psi_1}_{\Omega,*}f\|_1
 \le C_d(M+D_\Omega)\left(1+\sum_{j=1}^\infty h_j\right)\|f\|_{H^1},
\]
which proves \eqref{eq:nonmonotone}.
\end{proof}

Theorem~\ref{thm:nonmonotone} shows that, even when the angular kernel has Dini continuity and zero spherical mean, the uniform integral H\"ormander condition is not necessary for strong $H^1$--$L^1$ boundedness. Characterizing general nonmonotone cutoffs by radial averages, and further studying endpoint boundedness for continuous non-Dini cutoffs, are natural problems for future research.

\section{Endpoint regularity and stability of the Hessian of solutions to the Poisson equation}\label{sec:pde}

We now apply the preceding maximal-truncation estimates to the solitions of the Poisson equation
$-\Delta u=f$ on $\R^d$. Classical results describe the $L^1$ integrability of the
second derivatives of solutions when the data belong to the Hardy space
\cite{stein,feffermanstein}. Here we address a related approximation problem:
when $f\in H^1$, can all radial truncation scales of the singular-integral
representation of the Hessian be controlled uniformly in $L^1$? Does this
control remain stable when both the data and the truncation scale vary? The
results below give affirmative answers.

Let $\Gamma$ be the fundamental solution of $-\Delta$ on $\R^d$, so that
$-\Delta\Gamma=\delta_0$, where
\[
 \Gamma(x)=
 \begin{cases}
 \displaystyle\frac{|x|^{2-d}}{(d-2)\sigma_{d-1}},&d\ge3,\\[6pt]
 \displaystyle-\frac{1}{2\pi}\log|x|,&d=2.
 \end{cases}
\]
Here $\delta_0$ is the unit point mass at the origin and $\sigma_{d-1}$ is the
surface measure of $\Sph$. Since
$|D^2\Gamma(z)|\le C_d|z|^{-d}$, Taylor's formula gives, whenever $|y|>2|x|$,
\[
 \Gamma(x-y)=\Gamma(-y)+\nabla\Gamma(-y)\cdot x
 +O\bigl(|x|^2|y|^{-d}\bigr).
\]
To improve the decay of the integrand at infinity, we subtract the zeroth- and
first-order terms in this expansion. For $f\in H^1(\R^d)$, define the
renormalized Newtonian potential by
\begin{equation}\label{eq:poisson-normalization}
 u_f(x)=\int_{\R^d}\left\{\Gamma(x-y)
 -\ind_{\{|y|>1\}}\bigl[\Gamma(-y)+\nabla\Gamma(-y)\cdot x\bigr]\right\}
 f(y)\dd y.
\end{equation}
The integral is understood in $L^1_{\mathrm{loc}}$. Indeed, for
any $R\ge1$, if $|x|\le R$ and $|y|>2R$, then $|y|>2|x|$ and $|y|>1$.
The Taylor remainder therefore shows that, for $x$ in any bounded set, the
kernel in braces is $O(|y|^{-d})$ as $|y|\to\infty$. Since the subtracted
term is affine in $x$, it does not affect the equation or the second weak
derivatives of the solution.

For $1\le i,j\le d$, set
\begin{equation}\label{eq:poisson-kernel}
 K_{ij}(z)=\frac{\Omega_{ij}(z/|z|)}{|z|^d},
 \qquad
 \Omega_{ij}(\theta)=\frac{d\theta_i\theta_j-\delta_{ij}}{\sigma_{d-1}}.
\end{equation}
Here $\delta_{ij}$ is the Kronecker delta, and $\theta_i,\theta_j$ denote the
$i$th and $j$th coordinates of $\theta=z/|z|\in\Sph$. By rotational symmetry,
\[
 \int_{\Sph}\theta_i\theta_j\dd\sigma(\theta)
 =\frac{\delta_{ij}}{d}\sigma_{d-1}.
\]
Thus each $\Omega_{ij}$ has mean zero on the sphere and satisfies
\[
 \|\Omega_{ij}\|_{L^\infty(\Sph)}+D_{\Omega_{ij}}\le C_d.
\]
With the spherical principal-value convention, the second weak derivatives
of the Newtonian potential are given by \cite{stein}
\begin{equation}\label{eq:poisson-hessian}
 \partial_{ij}u_f=T_{\Omega_{ij}}f-\frac{\delta_{ij}}d f,
 \qquad 1\le i,j\le d.
\end{equation}
We denote the matrix of second weak derivatives (the Hessian) of the solution $u_f$ by
\[
 D^2u_f:=(\partial_{ij}u_f)_{i,j=1}^d
 =\left(T_{\Omega_{ij}}f-\frac{\delta_{ij}}d f\right)_{i,j=1}^d.
\]

For a standard radial cutoff $\psi$ and $\varepsilon>0$, define the truncated
Hessian approximation and its associated maximal function by
\begin{equation}\label{eq:poisson-maximal-def}
 \mathcal D_{\varepsilon,\psi}^{2} u_f
 :=\left(T_{\Omega_{ij},\varepsilon}^\psi f-\frac{\delta_{ij}}d f\right)_{i,j=1}^d,
 \qquad
 \mathcal D_{\psi,*}^{2}u_f
 :=\sup_{\varepsilon>0}|\mathcal D_{\varepsilon,\psi}^{2} u_f|,
\end{equation}
where $|A|=(\sum_{i,j}|A_{ij}|^2)^{1/2}$ is the Euclidean norm of a matrix.

\begin{theorem}[Endpoint estimate and radial Dini characterization for the Hessian]\label{cor:poisson-maximal}
Set
\[
 A_\psi:=\sup_{0\ne f\in H^1(\R^d)}
 \frac{\|\mathcal D_{\psi,*}^{2}u_f\|_1}{\|f\|_{H^1}}.
\]
If $\psi$ is a standard radial cutoff and $D_\psi<\infty$, then
\[
 A_\psi\le C_d(1+P+D_\psi).
\]
For every nondecreasing real-valued standard cutoff $\psi$, we have the
precise characterization
\begin{equation}\label{eq:poisson-characterization}
 A_\psi\asymp_d1+D_\psi,
\end{equation}
where both sides are allowed to be infinite. For the same cutoff $\psi_1$
constructed in Theorem~\ref{thm:nonmonotone}, we have
$D_{\psi_1}=\infty$ but $A_{\psi_1}\le C_d$.
\end{theorem}
\begin{proof}
By the triangle inequality,
\[
 \mathcal D_{\psi,*}^{2}u_f
 \le \sum_{i,j=1}^dT_{\Omega_{ij},*}^\psi f+|f|.
\]
The asserted upper bounds follow by applying
Theorems~\ref{thm:characterization}, \ref{thm:strong}, and
\ref{thm:nonmonotone}. For a nondecreasing standard cutoff, $P=1$.
Taking $i=1$ and $j=2$, we have $\Omega_{12}\ne0$ and $\delta_{12}=0$. Hence
\[
 \mathcal D_{\psi,*}^{2}u_f\ge T_{\Omega_{12},*}^\psi f.
\]
The lower bound in \eqref{eq:poisson-characterization} now follows from
Theorem~\ref{thm:characterization}.
\end{proof}

The necessity can be witnessed by a single atomic source. If $\psi$ is
nondecreasing and $D_\psi=\infty$, choose the atom $a$ supplied by
Theorem~\ref{thm:characterization} for $\Omega_{12}$. The classical Hardy-space
estimate \cite{feffermanstein} still gives $D^2u_a\in L^1$, whereas
$\mathcal D_{\psi,*}^{2}u_a\notin L^1$. For the nonmonotone cutoff $\psi_1$,
each nonzero component kernel also satisfies
$\mathcal H(\Omega_{ij},\psi_1)=\infty$, even though the maximal estimate
remains valid.

\begin{theorem}[Approximation stability under variable scales and data perturbations]\label{cor:poisson-convergence}
Fix a standard cutoff $\psi$ satisfying $D_\psi<\infty$, or take
$\psi=\psi_1$. For every $f,g\in H^1(\R^d)$,
\begin{equation}\label{eq:poisson-data-stability}
 \left\|\sup_{\varepsilon>0}
 |\mathcal D_{\varepsilon,\psi}^{2} u_f-\mathcal D_{\varepsilon,\psi}^{2} u_g|\right\|_1
 \le A_\psi\|f-g\|_{H^1}.
\end{equation}
Moreover, define
\[
 G_\eta(f):=\sup_{0<\varepsilon<\eta}
 |\mathcal D_{\varepsilon,\psi}^{2} u_f-D^2u_f|.
\]
Then
\begin{equation}\label{eq:poisson-uniform-convergence}
 \lim_{\eta\downarrow0}\|G_\eta(f)\|_1=0.
\end{equation}
In particular, if $f_n\to f$ in $H^1$ and $\varepsilon_n\to0$ as $n\to\infty$, then
\begin{equation}\label{eq:poisson-perturbed-approximation}
 \|\mathcal D_{\varepsilon_n,\psi}^{2} u_{f_n}-D^2u_f\|_1
 \longrightarrow0.
\end{equation}
\end{theorem}
\begin{proof}
Equation \eqref{eq:poisson-data-stability} follows immediately from linearity and the definition of $A_\psi$.
Next, we prove \eqref{eq:poisson-uniform-convergence}. By \eqref{eq:poisson-hessian} and
\eqref{eq:poisson-maximal-def}, to prove the almost-everywhere convergence of the truncated approximation matrix, it suffices to show that,
as $\varepsilon\rightarrow0$, for each $1\le i,j\le d$, we have
\[
 T_{\Omega_{ij},\varepsilon}^\psi f(x)\longrightarrow T_{\Omega_{ij}}f(x)
 .\qquad \text{a.e.}
\]
By the triangle inequality, we obtain
\begin{equation}\label{eq:poisson-truncation-difference}
\begin{aligned}
 |T_{\Omega_{ij},\varepsilon}^\psi f(x)-T_{\Omega_{ij}}f(x)|
 &\le |T_{\Omega_{ij},\varepsilon}^\psi f(x)-T_{\Omega_{ij},\varepsilon}f(x)|\\
 &\quad+|T_{\Omega_{ij},\varepsilon}f(x)-T_{\Omega_{ij}}f(x)|.
\end{aligned}
\end{equation}
Expanding $T_{\Omega_{ij},\varepsilon}^\psi f(x)$ and $T_{\Omega_{ij},\varepsilon}f(x)$
according to their definitions and using the property \eqref{eq:standard} of standard radial cutoffs, we obtain
\begin{align*}
 T_{\Omega_{ij},\varepsilon}^\psi f(x)-T_{\Omega_{ij},\varepsilon}f(x)
 &=\int_{\R^d}K_{ij}(z)
 \left[\psi\left(\frac{|z|}{\varepsilon}\right)
 -\ind_{\{|z|>\varepsilon\}}\right]f(x-z)\dd z\\
 &=\int_{\varepsilon<|z|<2\varepsilon}K_{ij}(z)
 \left[\psi\left(\frac{|z|}{\varepsilon}\right)-1\right]f(x-z)\dd z.
\end{align*}
By passing to polar coordinates and using the spherical cancellation property of $\Omega_{ij}$, we obtain
\begin{align*}
 &\int_{\varepsilon<|z|<2\varepsilon}K_{ij}(z)
 \left[\psi\left(\frac{|z|}{\varepsilon}\right)-1\right]\dd z\\
 &\qquad=\left(\int_\varepsilon^{2\varepsilon}
 \left[\psi\left(\frac r{\varepsilon}\right)-1\right]\frac{\dd r}{r}\right)
 \left(\int_{\Sph}\Omega_{ij}(\theta)\dd\sigma(\theta)\right)=0.
\end{align*}
Thus, we may subtract $f(x)$ in the above integral, yielding
\begin{align*}
 &T_{\Omega_{ij},\varepsilon}^\psi f(x)-T_{\Omega_{ij},\varepsilon}f(x)\\
 &\qquad=\int_{\varepsilon<|z|<2\varepsilon}K_{ij}(z)
 \left[\psi\left(\frac{|z|}{\varepsilon}\right)-1\right]
 \big[f(x-z)-f(x)\big]\dd z.
\end{align*}
Using $|K_{ij}(z)|\le C_d|z|^{-d}$ and $\|\psi\|_\infty=P$, we obtain
\begin{align*}
 &|T_{\Omega_{ij},\varepsilon}^\psi f(x)-T_{\Omega_{ij},\varepsilon}f(x)|\\
 &\qquad\le C_d(1+P)\varepsilon^{-d}
 \int_{|z|<2\varepsilon}|f(x-z)-f(x)|\dd z\\
 &\qquad\le\frac{C_d(1+P)}{|B(x,2\varepsilon)|}
 \int_{B(x,2\varepsilon)}|f(y)-f(x)|\dd y.
\end{align*}
Since $f\in H^1(\R^d)\subset L^1(\R^d)$, the Lebesgue differentiation theorem implies that
the right-hand side of the above inequality tends to zero almost everywhere as $\varepsilon\rightarrow0$, that is,
\[
 T_{\Omega_{ij},\varepsilon}^\psi f(x)-T_{\Omega_{ij},\varepsilon}f(x)
 \longrightarrow0.\qquad \text{a.e.}
\]
Next, by the classical principal-value convergence theorem for Calder\'on--Zygmund singular integrals \cite{stein},
for $f\in H^1(\R^d)\subset L^1(\R^d)$ we have
\[
 T_{\Omega_{ij},\varepsilon}f(x)\longrightarrow T_{\Omega_{ij}}f(x)
 \qquad \text{a.e.}\quad(\varepsilon\rightarrow0).
\]
Therefore, by \eqref{eq:poisson-truncation-difference}, we obtain
\[
 T_{\Omega_{ij},\varepsilon}^\psi f(x)\longrightarrow T_{\Omega_{ij}}f(x)
 \qquad \text{a.e.}\quad(\varepsilon\rightarrow0).
\]
Combining this with \eqref{eq:poisson-hessian} and \eqref{eq:poisson-maximal-def},
we obtain $\mathcal D_{\varepsilon,\psi}^2 u_f\to D^2u_f$ almost everywhere.
Consequently, as $\eta\rightarrow0$, we have $G_\eta(f)(x)\to0$ almost everywhere. Moreover, the above almost-everywhere convergence yields
$|D^2u_f|\le\mathcal D_{\psi,*}^{2}u_f$ almost everywhere, and hence
\[
 G_\eta(f)\le2\mathcal D_{\psi,*}^{2}u_f\in L^1,
\]
where the integrability follows from Theorem~\ref{cor:poisson-maximal}.
Both types of $\psi$ under consideration are continuous, so for each fixed $x$, the truncated integral is continuous with respect to $\varepsilon>0$
(by the dominated convergence theorem). Thus the supremum over scales in the definition of $G_\eta(f)$ may be restricted to positive rational numbers.
Together with the measurability result in Section~\ref{sec:prelim}, this shows that $G_\eta(f)$ is measurable.
Finally, by the dominated convergence theorem, we obtain
\[
 \lim_{\eta\downarrow0}\|G_\eta(f)\|_1=0.
\]
This proves \eqref{eq:poisson-uniform-convergence}.
Finally, by \eqref{eq:poisson-data-stability}, we have
\begin{align*}
 \|\mathcal D_{\varepsilon_n,\psi}^2 u_{f_n}-D^2u_f\|_1
 &\le\|\mathcal D_{\varepsilon_n,\psi}^2 u_{f_n}-\mathcal D_{\varepsilon_n,\psi}^2 u_f\|_1\\
 &\quad+\|\mathcal D_{\varepsilon_n,\psi}^2 u_f-D^2u_f\|_1\\
 &\le A_\psi\|f_n-f\|_{H^1}
 +\|G_{2\varepsilon_n}f\|_1.
\end{align*}
The first term converges to zero by \eqref{eq:poisson-data-stability}, and the second term converges to zero by \eqref{eq:poisson-uniform-convergence}.
This completes the proof of 
\eqref{eq:poisson-perturbed-approximation}.
\end{proof}

\textbf{Author Contributions}\quad Xin Cheng completed the research, all derivations and theorem verifications, and wrote the initial manuscript. Baode Li jointly checked the proofs and derivations line by line, assisted in confirming the validity of the results, and critically revised the manuscript. Both authors read and approved the final submission.

\vspace{1em}

\textbf{Data availability statement} \quad Data sharing is not applicable to this article as no datasets were generated or analyzed during the current study.

\vspace{1em}

\textbf{Conflict of Interest} \quad The authors declare no conflict of interest.

\vspace{1em}

\textbf{Acknowledge}\quad We thank Professor Xudong Lai for helpful discussions concerning the angular kernel of maximal singular integral operators.

\medskip
\small
\noindent\textsc{Xin Cheng$^{1,2}$}\par
\noindent 1. College of Mathematics and System Sciences, Xinjiang University, Urumqi 830017, Xinjiang, China.\par
\noindent 2. School of Mathematics and Statistics, Ankang University, Ankang 725000, Shaanxi, China.\par
\noindent E-mail: \href{mailto:Xincheng@aku.edu.cn}{Xincheng@aku.edu.cn}

\medskip
\noindent\textsc{Baode Li (corresponding author)}\par
\noindent College of Mathematics and System Sciences, Xinjiang University, Urumqi 830017, Xinjiang, China.\par
\noindent E-mail: \href{mailto:baodeli@xju.edu.cn}{baodeli@xju.edu.cn}
\end{document}